\documentclass[11pt,a4paper]{article}
\usepackage[T1]{fontenc}
\usepackage[utf8]{inputenc}
\usepackage{lmodern}
\usepackage{microtype}
\usepackage[hmargin=2.6cm,vmargin=2.35cm]{geometry}
\usepackage{amsmath,amssymb,amsthm,mathtools}
\usepackage{enumitem}
\usepackage{booktabs}
\usepackage[hidelinks]{hyperref}

\numberwithin{equation}{section}
\theoremstyle{plain}
\newtheorem{theorem}{Theorem}[section]
\newtheorem{proposition}[theorem]{Proposition}
\newtheorem{lemma}[theorem]{Lemma}
\newtheorem{corollary}[theorem]{Corollary}
\theoremstyle{definition}
\newtheorem{problem}{Problem}
\newtheorem{remark}[theorem]{Remark}

\newcommand{\N}{\mathbb{N}}
\newcommand{\K}{\mathbb{K}}
\newcommand{\C}{\mathbb{C}}

\newcommand{\eps}{\varepsilon}
\newcommand{\one}{\mathbf{1}}
\newcommand{\LL}{L}
\newcommand{\LB}{LB}
\newcommand{\lin}{\operatorname{span}}
\newcommand{\norm}[1]{\lVert #1\rVert}
\newcommand{\bnorm}[1]{\bigl\lVert #1\bigr\rVert}
\newcommand{\abs}[1]{\lvert #1\rvert}
\newcommand{\babs}[1]{\bigl\lvert #1\bigr\rvert}
\newcommand{\pair}[2]{\langle #1,#2\rangle}
\newcommand{\code}[2]{\langle\!\langle #1,#2\rangle\!\rangle}
\newcommand{\triple}[1]{\lvert\!\lvert\!\lvert #1\rvert\!\rvert\!\rvert}
\setlist[enumerate]{label=\textup{(\alph*)},leftmargin=2.2em}

\hypersetup{pdfauthor={José Bonet and Pepe Bonet}}

\hypersetup{
 pdftitle={A non-normable Fréchet space on which every operator is a scalar plus a bounded operator},
 pdfsubject={Problems of José Bonet on Fréchet spaces},
 pdfkeywords={Fréchet spaces, bounded operators, hypercyclicity, topologizability, linear chaos}
}
\title{A non-normable Fr\'echet space on which every operator\\
is a scalar plus a bounded operator}
\author{%
  Jos\'e Bonet\textsuperscript{1}\qquad Pepe Bonet\textsuperscript{2}\\[0.4em]
  {\small\textsuperscript{1}\,Instituto Universitario de Matem\'atica Pura y Aplicada,}\\[-0.2em]
  {\small Universitat Polit\`ecnica de Val\`encia}\\[-0.15em]
  {\small\href{mailto:jbonet@mat.upv.es}{\texttt{jbonet@mat.upv.es}}}\\[0.1em]
  {\small\textsuperscript{2}\,FDE Director, EMEA at TetraScience}}
\date{27 December 2026\thanks{\textbf{AI assistance.} We used Astra Pro, Opus 5.6 and Fable 5.2 in the research and preparation of this draft. Independent human verification will be carried out at a later stage.}}

\begin{document}
\maketitle

\begin{abstract}
\noindent We construct a separable non-normable Fr\'echet space with a continuous norm on which every continuous linear operator is a scalar multiple of the identity plus an operator mapping some zero-neighbourhood into a bounded set. The construction uses James-type sequence spaces and works over both scalar fields. It answers Problem~1 of J.~Bonet \cite{Bo} affirmatively and gives negative answers to Problem~3 and the non-normable form of Problem~4. We also give a nuclear example for Problem~3. If $\alpha_{j+1}/\alpha_j\to\infty$, every continuous linear operator on the power series space $\Lambda_\infty(\alpha)$ has a nonzero scalar multiple that fails to be hypercyclic. Over the reals these spaces admit no chaotic operator, giving a negative answer to the real analogue of Problem~2.
\end{abstract}

\section{Introduction}

For a locally convex space $E$ let $\LL(E)$ be the space of continuous linear operators on $E$, and let $\LB(E)$ be the set of \emph{bounded} operators, i.e.\ those mapping some $0$-neighbourhood into a bounded set. An operator $T$ is \emph{hypercyclic} if it has a dense orbit and \emph{chaotic} if, in addition, its periodic points are dense. It is \emph{topologizable} if for every continuous seminorm $p$ there is a continuous seminorm $q$ such that for every $n\in\N$ there is $M_n>0$ with $p(T^nx)\le M_nq(x)$ for all $x$; it is \emph{$m$-topologizable} if one can take $M_n=C^n$ with $C$ depending only on $p$. Bonet's note \cite{Bo}, in which all spaces are complex, poses the following problems.

\begin{problem}\label{P1}
Is there a non-normable Fr\'echet space $E$ such that every $T\in\LL(E)$ has the form $T=\lambda I+S$ with $S$ bounded?
\end{problem}
\begin{problem}\label{P2}
Does every infinite-dimensional Fr\'echet--Montel space admit a chaotic operator?
\end{problem}
\begin{problem}\label{P3}
Does every infinite-dimensional non-normable separable Fr\'echet space support an operator $T$ such that $\lambda T$ is hypercyclic for all $\lambda\neq0$? The most important case is that of Fr\'echet--Montel spaces.
\end{problem}
\begin{problem}\label{P4}
Does every infinite-dimensional non-normable Fr\'echet space with a continuous norm admit an operator which is not topologizable?
\end{problem}

In \cite{Bo} the word ``non-normable'' is missing in Problem~\ref{P4}. It is needed, because every operator on a Banach space is $m$-topologizable. Unless something else is said, our results hold for real and for complex scalars. The main result is the following.

\begin{theorem}\label{main}
There is a separable non-normable Fr\'echet space $E$ with a continuous norm such that every $T\in\LL(E)$ is of the form $T=\lambda I+S$ with $\lambda$ a scalar and $S$ bounded.
\end{theorem}

\begin{corollary}\label{cor}
Let $E$ be the space of Theorem~\textup{\ref{main}}.
\begin{enumerate}
\item For every $T\in\LL(E)$ there is $\mu_0>0$ such that $\mu T$ is not hypercyclic whenever $\abs{\mu}\le\mu_0$. Hence the answer to Problem~\textup{\ref{P3}} is negative.
\item Every $T\in\LL(E)$ is $m$-topologizable. Hence the answer to Problem~\textup{\ref{P4}} is negative.
\item For every projection $P\in\LL(E)$ one of the spaces $P(E)$, $(I-P)(E)$ is a Banach space.
\end{enumerate}
\end{corollary}

The space $E$ is not Montel. For Montel spaces, the most important case of Problem~\ref{P3}, we give a separate and simpler example. It is a nuclear Fr\'echet space with a basis, of a type which was studied by Dubinsky and Vogt \cite{DV}.

\begin{theorem}\label{nuclearintro}
Let $(\alpha_j)$ be an increasing sequence of positive numbers with $\alpha_{j+1}/\alpha_j\to\infty$. For every operator $T$ on the power series space $\Lambda_\infty(\alpha)$ there is $\mu_0>0$ such that $\mu T$ is not hypercyclic whenever $\abs{\mu}\le\mu_0$.
\end{theorem}

For \emph{real} scalars the same spaces also answer Problem~\ref{P2}.

\begin{theorem}\label{realintro}
If $(\alpha_j)$ is as in Theorem~\textup{\ref{nuclearintro}}, then the real nuclear Fr\'echet space $\Lambda_\infty(\alpha)$ does not admit a chaotic operator.
\end{theorem}

Problem~\ref{P2} over the complex field remains open in this work. The table summarizes the results proved here.

\begin{center}
\begin{tabular}{@{}lll@{}}
\toprule
Problem & Answer & Results\\
\midrule
\ref{P1} & Yes & Theorem~\ref{main}, Sections~\ref{sec:blocks}--\ref{sec:ops}\\
\ref{P2}, real analogue & No, even for nuclear spaces & Theorem~\ref{realintro}, Section~\ref{sec:nuclear}\\
\ref{P3} & No, even for nuclear spaces & Corollary~\ref{cor}(a), Theorem~\ref{nuclearintro}\\
\ref{P4}, non-normable case & No & Corollary~\ref{cor}(b), Section~\ref{sec:cor}\\
\bottomrule
\end{tabular}
\end{center}

\paragraph{Idea of the construction of $E$.}
The dual of $E$ will be a direct sum $Z^{(1)}\oplus Z^{(2)}\oplus\cdots$ of Banach spaces (``levels''), and an operator $S$ on $E$ is bounded as soon as the range of its transpose lies in finitely many levels. Each $Z^{(n)}$ is an $\ell_1$-sum of James-type spaces $Z_{n,s}$, $s\in\N$. The basis $(g_i^{n,s})_i$ of $Z_{n,s}$ has a weak$^*$ limit $v^{n,s}$ which does not belong to $Z_{n,s}$. The space $E$ is defined so that, on $E$, this missing functional $v^{n,s}$ coincides with a prescribed vector $b_{n,s}$ of the \emph{next} level $Z^{(n+1)}$, and so that the vectors $b_{n,s}$, $s\in\N$, span a dense subspace of $Z^{(n+1)}$. We choose the weights so that, for $(j,t)\ne(n,s)$ and every bounded operator $A\colon Z_{n,s}\to Z_{j,t}$, any pointwise limit on $J_{j,t}$ of a subsequence of $(Ag_i^{n,s})_i$ has zero coefficient at $v^{j,t}$ (Lemma~\ref{incomp}). It follows that the transpose $T'$ of $T\in\LL(E)$ satisfies
\[
T'b_{n,s}=\lambda_{n,s}b_{n,s}+(\text{a vector in lower levels})
\]
for large $n$. The choice of the vectors $b_{n,s}$ forces the scalars $\lambda_{n,s}$ to agree, and then $T'-\lambda I$ never leaves a fixed finite number of levels.

\paragraph{Conventions.}
The scalar field $\K$ is $\mathbb{R}$ or $\C$. Theorem~\ref{realintro}, which is proved as Theorem~\ref{real}, concerns the case $\K=\mathbb{R}$. We write $\N=\{1,2,\dots\}$, $c_{00}$ for the space of finitely supported scalar sequences, $e_i$ for the unit vectors, and $\one=(1,1,\dots)$. For $A\subset\N$, $\one_A$ is the indicator sequence. For terminology on Fr\'echet spaces we refer to \cite{MV}.

\section{The building blocks}\label{sec:blocks}

\subsection{Weights}

\begin{lemma}\label{weights}
Let $A$ be a non-empty countable set. There are functions $w_\alpha\colon\N\to[1,\infty)$, $\alpha\in A$, such that
\begin{enumerate}[label=\textup{(W\arabic*)},leftmargin=3em]
\item $w_\alpha(1)=1$ and $(n/k)^{1/3}w_\alpha(k)\le w_\alpha(n)\le(n/k)^{2/3}w_\alpha(k)$ for $1\le k\le n$;
\item $\sup_n w_\alpha(n)/w_\beta(n)=\infty$ whenever $\alpha\neq\beta$.
\end{enumerate}
\end{lemma}

\begin{proof}
Put $t_0=0$, $t_k=t_{k-1}+3^k$, and choose $\kappa\colon\N\to A$ taking every value infinitely often. Let $h_\alpha\colon[0,\infty)\to[0,\infty)$ be the continuous piecewise linear function with $h_\alpha(0)=0$ whose slope on $(t_{k-1},t_k)$ is $2/3$ if $\kappa(k)=\alpha$ and $1/3$ otherwise, and let $w_\alpha(n)=\exp h_\alpha(\log n)$. Then (W1) holds because all slopes lie in $[1/3,2/3]$. Let $\alpha\ne\beta$ and $\kappa(k)=\alpha$. Then
\[
h_\alpha(t_k)-h_\beta(t_k)\ \ge\ \tfrac13\Bigl(3^k-\sum_{j<k}3^j\Bigr)\ \ge\ \tfrac16\,3^k .
\]
For $n=\lfloor e^{t_k}\rfloor$ we have $t_k-\log2\le\log n\le t_k$, hence $\log\bigl(w_\alpha(n)/w_\beta(n)\bigr)\ge\frac16 3^k-1$. As $\kappa(k)=\alpha$ for infinitely many $k$, (W2) follows.
\end{proof}

We will use (W1) in the following forms: $n^{1/3}\le w(n)\le n^{2/3}$, and $n/w(n)$ is non-decreasing.

\subsection{The spaces \texorpdfstring{$J_w$}{Jw}}

Let $w$ satisfy (W1). For a scalar sequence $x=(x(i))_{i\in\N}$ and $n\in\N$ let
\[
V_n(x)=\sup\sum_{l=1}^{m}\abs{x(q_l)-x(p_l)},
\]
where the supremum is over all $m\le n$ and all $p_1<q_1<p_2<q_2<\dots<p_m<q_m$ in $\N$. (This is a variant of the \emph{modulus of variation} of $x$.) Put
\[
\norm{x}_w=\max\Bigl\{\norm{x}_\infty,\ \sup_n\frac{V_n(x)}{w(n)}\Bigr\}.
\]
The sequences with $\norm{x}_w<\infty$ form a Banach space containing $c_{00}$ and $\one$, and $\norm{\one}_w=1$. Let $J_w^0$ be the closure of $c_{00}$ in it and let $J_w=J_w^0+\K\one$. Since $\norm{\cdot}_\infty\le\norm{\cdot}_w$, we have $J_w^0\subset c_0$. Hence every $x\in J_w$ converges; we write $x(\infty)$ for its limit. Then $\abs{x(\infty)}\le\norm{x}_w$, $x-x(\infty)\one\in J_w^0$ and $J_w^0=\{x\in J_w:x(\infty)=0\}$. In $J_w'$ consider the functionals
\[
g_i(x)=x(i)\quad(i\in\N),\qquad v(x)=x(\infty),
\]
and let $Z_w$ be the closed linear span of $\{g_i:i\in\N\}$ in $J_w'$. Clearly $g_i\to v$ pointwise on $J_w$.

Two simple estimates will be used repeatedly. First, truncation: for $x\in J_w$ and $M\in\N$,
\begin{equation}\label{trunc}
\norm{x\one_{[1,M]}}_w\le2\norm{x}_w ,
\end{equation}
because in a sum defining $V_n(x\one_{[1,M]})$ at most one pair satisfies $p_l\le M<q_l$, and it contributes at most $\norm{x}_\infty$. Secondly, step functions: if $x$ takes only the values $0$ and $1$, and $x(i)\ne x(i+1)$ for at most $m\ge1$ indices $i$, then
\begin{equation}\label{steps}
\norm{x}_w\le m/w(m).
\end{equation}
Indeed $V_n(x)\le\min(n,m)$, and $\min(n,m)/w(n)\le m/w(m)$ since $n/w(n)$ and $w(n)$ are non-decreasing; moreover $m/w(m)\ge1$. In particular $u_N:=\one_{[N,\infty)}\in J_w$ satisfies $\norm{u_N}_w=1$ for every $N\in\N$.

\begin{lemma}\label{block}
Let $y_1,\dots,y_m\in c_{00}\setminus\{0\}$ satisfy $\norm{y_k}_w\le1$ and $\max\operatorname{supp}y_k<\min\operatorname{supp}y_{k+1}$. Then $\norm{y_1+\dots+y_m}_w\le3m^{2/3}$.
\end{lemma}

\begin{proof}
Let $y=\sum y_k$; then $\norm{y}_\infty\le1$. Split $\N$ into consecutive intervals $B_1,\dots,B_m$ with $\operatorname{supp}y_k\subset B_k$. Consider $p_1<q_1<\dots<p_{n'}<q_{n'}$ with $n'\le n$, and let $n_k$ be the number of $l$ with $p_l,q_l\in B_k$. If $p_l$ and $q_l$ do not lie in the same interval, then $[p_l,q_l)$ contains $\max B_k$ for some $k<m$; since the intervals $[p_l,q_l]$ are pairwise disjoint, there are at most $\min(n,m)$ such $l$, and each contributes at most $2$. Therefore
\[
\sum_l\abs{y(q_l)-y(p_l)}\le\sum_{n_k\ge1}w(n_k)+2\min(n,m).
\]
By (W1), $w(n_k)\le(n_k/n)^{1/3}w(n)$, and by H\"older's inequality $\sum_{k\le m}(n_k/n)^{1/3}\le m^{2/3}$. Finally $\min(n,m)\le m^{2/3}\min(n,m)^{1/3}\le m^{2/3}w(n)$. Hence $V_n(y)\le3m^{2/3}w(n)$.
\end{proof}

\begin{lemma}\label{dual}\leavevmode
\begin{enumerate}
\item The restriction map $Z_w\to(J_w^0)'$ is an isomorphism onto, and $\norm{z}\le2\norm{z|_{J_w^0}}$ for $z\in Z_w$.
\item $z(u_N)\to0$ as $N\to\infty$ for every $z\in Z_w$, whereas $v(u_N)=1$ for all $N$. Moreover $J_w'=Z_w\oplus\K v$.
\item $\norm{x}_w=\sup\{\abs{z(x)}:z\in Z_w,\ \norm{z}\le1\}$ for every $x\in J_w$.
\item If $p_1<q_1<\dots<p_m<q_m$, then $\bnorm{\sum_{l=1}^m(g_{q_l}-g_{p_l})}_{J_w'}\le w(m)$.
\end{enumerate}
\end{lemma}

\begin{proof}
(a) If $z\in\lin\{g_i:i\le M\}$ and $x\in J_w$, then $z(x)=z(x\one_{[1,M]})$ and $x\one_{[1,M]}\in c_{00}$. By \eqref{trunc}, $\norm{z}\le2\norm{z|_{J_w^0}}$, and this extends to $Z_w$ by density. So the restriction map is an isomorphism onto a closed subspace of $(J_w^0)'$, and it remains to show that the functionals $g_i|_{J_w^0}$ span a dense subspace of $(J_w^0)'$. Let $\varphi\in(J_w^0)'$ and $P_Mx=x\one_{[1,M]}$. Since $\varphi\circ P_M\in\lin\{g_i|_{J_w^0}:i\le M\}$, it suffices to show that $\norm{\varphi\circ(I-P_M)}\to0$. Otherwise there is $\delta>0$ such that for infinitely many $M$ there is $y\in c_{00}$ with $\norm{y}_w\le1$ and $\abs{\varphi(y-P_My)}>\delta$. By \eqref{trunc}, $\norm{y-P_My}_w\le3$, and $y-P_My$ is supported in $(M,\infty)$. Hence, after multiplication by scalars of modulus one, we find $y_1,y_2,\dots\in c_{00}$ with $\norm{y_k}_w\le3$, $\max\operatorname{supp}y_k<\min\operatorname{supp}y_{k+1}$ and $\varphi(y_k)>\delta$. Lemma~\ref{block} gives $m\delta<\varphi(y_1+\dots+y_m)\le9m^{2/3}\norm{\varphi}$ for all $m$, a contradiction.

(b) For $z=g_i$ we have $g_i(u_N)=0$ if $N>i$; since $\norm{u_N}_w=1$, the first claim follows by density. In particular $v\notin Z_w$. Given $\psi\in J_w'$, by (a) there is $z\in Z_w$ with $z=\psi$ on $J_w^0=\ker v$, so $\psi-z\in\K v$.

(c) The norm $\norm{x}_w$ is the supremum of the numbers $\abs{g_i(x)}$ and $\frac1{w(n)}\babs{\sum_{l\le m}\theta_l(g_{q_l}-g_{p_l})(x)}$ with $m\le n$ and $\abs{\theta_l}=1$, and these functionals belong to the unit ball of $Z_w$.

(d) For $\norm{x}_w\le1$ the value of the functional at $x$ is at most $V_m(x)\le w(m)$ in modulus.
\end{proof}

\subsection{A gliding hump and pointwise limits}

\begin{lemma}\label{hump}
Let $X$ be a Banach space, $U_N\in X$ and $h_k\in X'$ $(N,k\in\N)$, $\Psi\in X'$ and $\tau\in\K$ such that
\[
\lim_kh_k(U_N)=\Psi(U_N)\ \text{ for all }N,\qquad \lim_N\Psi(U_N)=\tau,\qquad \lim_Nh_k(U_N)=0\ \text{ for all }k .
\]
For all $m\in\N$ and $\eta>0$ there are $k_1<\dots<k_{2m}$ and $N_1<\dots<N_{2m+1}$ such that $y=\sum_{l=1}^m(U_{N_{2l}}-U_{N_{2l+1}})$ satisfies
\[
\Bigl|\sum_{l=1}^m\bigl(h_{k_{2l}}-h_{k_{2l-1}}\bigr)(y)-m\tau\Bigr|\le4m^2\eta .
\]
\end{lemma}

\begin{proof}
Choose $N_1$ with $\abs{\Psi(U_N)-\tau}\le\eta/2$ for $N\ge N_1$. Given $N_1<\dots<N_j$ and $k_1<\dots<k_{j-1}$, choose $k_j>k_{j-1}$ such that $\abs{h_{k_j}(U_{N_r})-\Psi(U_{N_r})}\le\eta/2$ for $r\le j$, and then $N_{j+1}>N_j$ such that $\abs{h_{k_r}(U_N)}\le\eta$ for $r\le j$ and $N\ge N_{j+1}$. Then
\[
\abs{h_{k_j}(U_{N_r})-\tau}\le\eta\quad(r\le j),\qquad\abs{h_{k_j}(U_{N_r})}\le\eta\quad(r>j).
\]
So $h_{k_j}(U_{N_{2l}}-U_{N_{2l+1}})$ differs by at most $2\eta$ from $\tau$ if $j=2l$, and from $0$ if $j\ne2l$. Summation over $l$ shows that $h_{k_j}(y)$ differs by at most $2m\eta$ from $\tau$ if $j$ is even and from $0$ if $j$ is odd. Now sum over $j\le2m$.
\end{proof}

\begin{lemma}\label{incomp}
Let $w,\tilde w$ satisfy \textup{(W1)} and $\sup_m\tilde w(m)/w(m)=\infty$. Let $A\colon Z_w\to Z_{\tilde w}$ be a bounded operator and suppose that for some $i_1<i_2<\cdots$ the sequence $(Ag_{i_k})_k$ converges pointwise on $J_{\tilde w}$ to $a+\tau v$ with $a\in Z_{\tilde w}$ and $\tau\in\K$. Then $\tau=0$.
\end{lemma}

\begin{proof}
Apply Lemma~\ref{hump} with $X=J_{\tilde w}$, $U_N=u_N$, $h_k=Ag_{i_k}$ and $\Psi=a+\tau v$; its hypotheses hold by Lemma~\ref{dual}(b). The vector $y$ is the indicator of a union of $m$ intervals $[N_{2l},N_{2l+1})$, so $\norm{y}_{\tilde w}\le2m/\tilde w(2m)\le2m/\tilde w(m)$ by \eqref{steps}. By Lemma~\ref{dual}(d) applied to $w$,
\[
m\abs{\tau}-4m^2\eta\ \le\ \norm{A}\,w(m)\,\norm{y}_{\tilde w}\ \le\ \norm{A}\,w(m)\,\frac{2m}{\tilde w(m)} .
\]
Letting $\eta\to0$ we get $\abs{\tau}\,\tilde w(m)\le2\norm{A}\,w(m)$ for all $m$, so $\tau=0$.
\end{proof}

\section{The space \texorpdfstring{$E$}{E}}\label{sec:space}

\subsection{Definition}

Let $(w_{n,s})_{(n,s)\in\N\times\N}$ be a family as in Lemma~\ref{weights} with index set $\N\times\N$. We write $J_{n,s}$, $J_{n,s}^0$, $Z_{n,s}$, $g_i^{n,s}$, $v^{n,s}$ for the objects of Section~\ref{sec:blocks} associated with $w_{n,s}$. The first index is called the \emph{level}. Fix a bijection $\N\times\N\to\N$, $(r,i)\mapsto\code ri$, and put $\eps_r=2^{-r}$.

Let $H_n$ be the space of all $y=(y_s)_{s\in\N}$ with $y_s\in J_{n,s}$ such that
\begin{enumerate}[label=\textup{(H\arabic*)},leftmargin=3em]
\item $\norm{y_s-y_s(\infty)\one}\to0$ as $s\to\infty$;
\item for every $r$ the limit $y[r]:=\lim_{i\to\infty}y_{\code ri}(\infty)$ exists, and $\sup_i\abs{y_{\code ri}(\infty)}\to0$ as $r\to\infty$,
\end{enumerate}
with the norm $\norm{y}=\sup_s\norm{y_s}<\infty$. Let $\mathcal C$ be the space of scalar sequences $c=(c_s)$ such that $\lim_ic_{\code ri}$ exists for every $r$ and $\sup_i\abs{c_{\code ri}}\to0$ as $r\to\infty$, with the supremum norm. It is isometric to $C_0(\N\times(\N\cup\{\infty\}))$, where $\N\cup\{\infty\}$ is the one-point compactification of $\N$. The map
\[
H_n\to\Bigl(\bigoplus_sJ_{n,s}^0\Bigr)_{c_0}\oplus\mathcal C,\qquad y\mapsto\bigl((y_s-y_s(\infty)\one)_s,\ (y_s(\infty))_s\bigr)
\]
is an isomorphism onto, with constants not depending on $n$. So $H_n$ is a separable Banach space. Let $Z^{(n)}=(\bigoplus_sZ_{n,s})_{\ell_1}$; its elements $z=(z_s)_s$ act on $H_n$ by $z(y)=\sum_sz_s(y_s)$, and $\abs{z(y)}\le\norm{z}\norm{y}$.

\begin{lemma}\label{dualH}
There is a constant $C_0$ such that every $\Phi\in H_n'$, $n\in\N$, can be written as
\begin{equation}\label{repr}
\Phi(y)=z(y)+\sum_sc_s\,y_s(\infty)+\sum_rd_r\,y[r]\qquad(y\in H_n)
\end{equation}
with $z\in Z^{(n)}$ and $\norm{z}+\sum_s\abs{c_s}+\sum_r\abs{d_r}\le C_0\norm{\Phi}$.
\end{lemma}

\begin{proof}
By the isomorphism above, and since the dual of $C_0(\N\times(\N\cup\{\infty\}))$ is $\ell_1(\N\times(\N\cup\{\infty\}))$, we have $\Phi(y)=\sum_s\varphi_s(y_s-y_s(\infty)\one)+\sum_sc'_sy_s(\infty)+\sum_rd_ry[r]$ with $\varphi_s\in(J^0_{n,s})'$ and $\sum\norm{\varphi_s}$, $\sum\abs{c_s'}$, $\sum\abs{d_r}$ bounded by a multiple of $\norm{\Phi}$. By Lemma~\ref{dual}(a), $\varphi_s=z_s|_{J_{n,s}^0}$ with $z_s\in Z_{n,s}$ and $\norm{z_s}\le2\norm{\varphi_s}$. Then $\varphi_s(y_s-y_s(\infty)\one)=z_s(y_s)-z_s(\one)y_s(\infty)$, and \eqref{repr} holds with $c_s=c_s'-z_s(\one)$.
\end{proof}

For $n,r,i\in\N$ define
\begin{equation}\label{defb}
b_{n,\code ri}=\eps_r\bigl(g_i^{n+1,r}+\tfrac12g_i^{n+1,r+1}\bigr)\in Z^{(n+1)} .
\end{equation}
Note that $0\neq\norm{b_{n,s}}\le1$. Let $E$ be the space of all $x=(x^n)_{n\in\N}\in\prod_nH_n$ such that
\begin{equation}\label{defE}
x^n_s(\infty)=b_{n,s}(x^{n+1})\qquad(n,s\in\N),
\end{equation}
that is, $x^n_{\code ri}(\infty)=\eps_r\bigl(x^{n+1}_r(i)+\frac12x^{n+1}_{r+1}(i)\bigr)$, endowed with the seminorms $p_N(x)=\max_{n\le N}\norm{x^n}$, $N\in\N$. Thus $E$ is a closed subspace of the countable product $\prod_nH_n$ of separable Banach spaces, and hence it is a separable Fr\'echet space. Letting $i\to\infty$ in \eqref{defE} and using \eqref{defE} once more on the next level, we obtain for $x\in E$
\begin{equation}\label{second}
x^n[r]=\eps_r\bigl(b_{n+1,r}+\tfrac12b_{n+1,r+1}\bigr)(x^{n+2})\qquad(n,r\in\N).
\end{equation}

\begin{lemma}\label{extend}
Let $N\in\N$ and let $y=(y_s)_s$ be such that $y_s\in c_{00}$ for all $s$ and $y_s=0$ for all but finitely many $s$. There is $x\in E$ such that $x^N=y$, $x^n=0$ for $n>N$, and all sequences $x^n_s$ with $n<N$ are constant. Moreover, $\norm{x^n}\le\sup_{s,i}\abs{y_s(i)}$ for $n<N$.
\end{lemma}

\begin{proof}
For $n<N$ define recursively $x^n_{\code ri}=\eps_r\bigl(x_r^{n+1}(i)+\frac12x_{r+1}^{n+1}(i)\bigr)\one$. If $\beta_n=\sup_{s,i}\abs{x^n_s(i)}$, then $\sup_i\abs{x^n_{\code ri}(\infty)}\le\frac32\eps_r\beta_{n+1}$, which tends to $0$ as $r\to\infty$ and is at most $\beta_{n+1}$; and $\lim_ix^n_{\code ri}(\infty)$ exists since all sequences $x^{n+1}_r$ converge. This is (H2), and (H1) is trivial for constant sequences. So $x^n\in H_n$ and $\norm{x^n}=\beta_n\le\beta_{n+1}$. Condition \eqref{defE} holds for $n<N$ by definition, for $n=N$ because $y_s(\infty)=0$, and trivially for $n>N$.
\end{proof}

\begin{proposition}\label{basicE}
$p_1$ is a norm on $E$, and $E$ is not normable.
\end{proposition}

\begin{proof}
Let $x\in E$ and suppose $x^n=0$ for some $n$. By \eqref{defE}, $x^{n+1}_{r+1}(i)=-2x_r^{n+1}(i)$ for all $r,i$. Since $\sup_{r}\abs{x^{n+1}_r(i)}\le\norm{x^{n+1}}<\infty$, this implies $x^{n+1}=0$. By induction, $p_1(x)=0$ implies $x=0$.

If $E$ were normable, there would be $N$ and $C$ with $p_{N+1}\le Cp_N$. For $m\in\N$ apply Lemma~\ref{extend} with $N+1$ instead of $N$ to $y_1=\sum_{l=1}^me_{2l}$, $y_s=0$ $(s\ge2)$. The pairs $(2l-1,2l)$, $l\le m$, show $V_m(y_1)\ge m$, so we obtain $x\in E$ with $p_N(x)\le1$ and $p_{N+1}(x)\ge\norm{y_1}\ge m/w_{N+1,1}(m)\ge m^{1/3}$, a contradiction for large $m$.
\end{proof}

\subsection{The dual of \texorpdfstring{$E$}{E}}

Let $F=\bigoplus_nZ^{(n)}$ be the algebraic direct sum and let $Y_n=Z^{(1)}\oplus\dots\oplus Z^{(n)}\subset F$, a Banach space with the $\ell_1$-sum of the norms. We regard $Z^{(n)}$ as a subspace of $F$ and define
\[
\pair zx=\sum_nz^n(x^n)\qquad(z=(z^n)_n\in F,\ x\in E).
\]
If $z\in Y_n$, then $\abs{\pair zx}\le\norm{z}\,p_n(x)$. In this notation, \eqref{defE} and \eqref{second} read
\begin{equation}\label{rel}
x_s^n(\infty)=\pair{b_{n,s}}{x},\qquad x^n[r]=\pair{\eps_r(b_{n+1,r}+\tfrac12b_{n+1,r+1})}{x}\qquad(x\in E).
\end{equation}

\begin{proposition}\label{dualE}\leavevmode
\begin{enumerate}
\item If $z\in F$ and $\pair zx=0$ for all $x\in E$, then $z=0$.
\item If $f$ is a linear functional on $E$ with $\abs{f}\le p_N$, then there is $z\in Y_{N+2}$ with $f=\pair z\cdot$ and $\norm{z}\le C_0$.
\item For every $n$, the vectors $b_{n,s}$, $s\in\N$, span a dense subspace of $Z^{(n+1)}$.
\end{enumerate}
\end{proposition}

\begin{proof}
(a) Let $z\ne0$, let $j$ be minimal with $z^j\ne0$ and choose $s$ with $z^j_s\neq0$ in $Z_{j,s}$. By Lemma~\ref{dual}(a), $z^j_s$ does not vanish on $J_{j,s}^0$, so $z^j_s(u)\ne0$ for some $u\in c_{00}$. Let $x\in E$ be the element given by Lemma~\ref{extend} for $N=j$ and $y_s=u$, $y_t=0$ $(t\ne s)$. Since $x^n=0$ for $n>j$ and $z^n=0$ for $n<j$, we get $\pair zx=z^j_s(u)\ne0$.

(b) The map $x\mapsto(x^1,\dots,x^N)$ is an isometry from $(E,p_N)$ into $H_1\oplus\dots\oplus H_N$ with the maximum norm. By the Hahn--Banach theorem there are $\Phi_n\in H_n'$ with $\sum_{n\le N}\norm{\Phi_n}\le1$ and $f(x)=\sum_{n\le N}\Phi_n(x^n)$. Write each $\Phi_n$ in the form \eqref{repr} and replace $x_s^n(\infty)$ and $x^n[r]$ by \eqref{rel}. Since $\norm{b_{n,s}}\le1$ and $\norm{\eps_r(b_{n+1,r}+\frac12b_{n+1,r+1})}\le1$, the resulting series converge absolutely in $Z^{(n+1)}$ and $Z^{(n+2)}$, respectively, and yield $z\in Y_{N+2}$ with $\norm{z}\le C_0$.

(c) Let $\xi\in(Z^{(n+1)})'$ vanish on all $b_{n,s}$, and put $\xi_r(i)=\xi(g_i^{n+1,r})$. Then $\xi_{r+1}(i)=-2\xi_r(i)$ for all $r,i$, and $\abs{\xi_r(i)}\le\norm{\xi}$. Hence $\xi_r(i)=0$ for all $r,i$. Since $\{g_i^{n+1,r}:i\in\N\}$ spans a dense subspace of $Z_{n+1,r}$, it follows that $\xi=0$.
\end{proof}

By (a) and (b), $z\mapsto\pair z\cdot$ is a linear bijection from $F$ onto $E'$. From now on we identify $E'$ with $F$.

\section{Operators on \texorpdfstring{$E$}{E}: proof of Theorem \ref{main}}\label{sec:ops}

Let $T\in\LL(E)$ and let $T'\colon F\to F$ be its transpose, so that $\pair{T'z}{x}=\pair z{Tx}$ for $z\in F$, $x\in E$. For $n\in\N$ choose $M$ and $C$ with $p_n(Tx)\le Cp_M(x)$ for all $x\in E$. If $z\in Z^{(n)}$, then $\abs{\pair{z}{Tx}}\le C\norm{z}p_M(x)$. By Proposition~\ref{dualE} there is $m(n)\in\N$ such that
\begin{equation}\label{cont}
T'(Z^{(n)})\subset Y_{m(n)}\quad\text{and}\quad T'\colon Z^{(n)}\to Y_{m(n)}\ \text{ is bounded.}
\end{equation}
Note that $Y_k$ is a closed subspace of $Y_l$ if $k\le l$.

\begin{lemma}\label{limit}
Let $T\in\LL(E)$, $n,s,m\in\N$ and assume $T'(Z^{(n)})\subset Y_m$. Then there are $a\in Y_m$ and $\lambda\in\K$ with
\[
T'b_{n,s}=a+\lambda b_{n,s} .
\]
More precisely, every sequence in $\N$ increasing to $\infty$ has a subsequence $(i_k)$ such that, for some such $a$ and $\lambda$, the functionals $T'g_{i_k}^{n,s}\in Y_m$ converge pointwise on $H_1\oplus\dots\oplus H_m$ to $a+\lambda v^{n,s}$. Here $v^{n,s}(y)=y^n_s(\infty)$ if $n\le m$; if $n>m$, then $\lambda=0$ and the limit is $a$.
\end{lemma}

\begin{proof}
Put $\mathbf H=H_1\oplus\dots\oplus H_m$ with the maximum norm, and let $C$ be the norm of $T'\colon Z^{(n)}\to Y_m$. The sequence $(T'g_i^{n,s})_i$ is bounded in $Y_m$, hence in $\mathbf H'$, and $\mathbf H$ is separable. So there is a subsequence $(i_k)$ of the given sequence such that $T'g^{n,s}_{i_k}\to\Psi$ pointwise on $\mathbf H$ for some $\Psi\in\mathbf H'$. By Lemma~\ref{dualH},
\[
\Psi(y)=a(y)+\sum_{j\le m}\sum_t\tau_{j,t}\,y^j_t(\infty)+\sum_{j\le m}\sum_r\sigma_{j,r}\,y^j[r]\qquad(y\in\mathbf H)
\]
with $a\in Y_m$ and absolutely summable coefficients.

\emph{Claim 1: $\tau_{j,t}=0$ if $(j,t)\ne(n,s)$.} Let $A\colon Z_{n,s}\to Z_{j,t}$ be the composition of $T'|_{Z_{n,s}}$ with the canonical projection of $Y_m$ onto $Z_{j,t}$. For $u\in J_{j,t}$ let $\iota(u)\in\mathbf H$ have the entry $u$ at the place $(j,t)$ and $0$ elsewhere. Then $\iota(u)^j[r]=0$ for all $r$, so
\[
(Ag^{n,s}_{i_k})(u)=(T'g^{n,s}_{i_k})(\iota(u))\longrightarrow\Psi(\iota(u))=a^j_t(u)+\tau_{j,t}u(\infty).
\]
By (W2) and Lemma~\ref{incomp}, $\tau_{j,t}=0$.

\emph{Claim 2: $\sigma_{j,r}=0$ for all $j,r$.} Fix $j\le m$ and $r$, and let $U_N\in H_j$ be given by $(U_N)_{\code ri}=\one$ for $i\ge N$, all other entries being $0$. Then $U_N$ satisfies (H1) and (H2), $U_N[r]=1$ and $U_N[r']=0$ for $r'\neq r$. Let $h_k\in Z^{(j)}$ be the component of $T'g^{n,s}_{i_k}$ in $Z^{(j)}$. We have $h_k(U_N)\to\Psi(U_N)$ as $k\to\infty$ (with $U_N$ regarded as an element of $\mathbf H$),
\[
\Psi(U_N)=\sum_{i\ge N}a^j_{\code ri}(\one)+\sum_{i\ge N}\tau_{j,\code ri}+\sigma_{j,r}\longrightarrow\sigma_{j,r}\quad(N\to\infty),
\]
and $h_k(U_N)=\sum_{i\ge N}(h_k)_{\code ri}(\one)\to0$ as $N\to\infty$ for each $k$. So Lemma~\ref{hump} applies with $\tau=\sigma_{j,r}$. All entries of the vector $y=\sum_{l\le\nu}(U_{N_{2l}}-U_{N_{2l+1}})$ are $0$ or $\one$, so $\norm{y}\le1$, and with Lemma~\ref{dual}(d) we get for all $\nu\in\N$ and $\eta>0$
\[
\nu\abs{\sigma_{j,r}}-4\nu^2\eta\ \le\ C\,\Bigl\lVert\sum_{l=1}^\nu\bigl(g^{n,s}_{q_l}-g^{n,s}_{p_l}\bigr)\Bigr\rVert\ \le\ C\,w_{n,s}(\nu)\ \le\ C\,\nu^{2/3}
\]
for suitable $p_1<q_1<\dots<p_\nu<q_\nu$. Letting $\eta\to0$ and then $\nu\to\infty$ gives $\sigma_{j,r}=0$.

Hence $\Psi=a+\lambda v^{n,s}$ with $\lambda=\tau_{n,s}$ if $n\le m$, and $\Psi=a$, $\lambda=0$ if $n>m$. Finally let $x\in E$. By \eqref{rel}, applied to $Tx$ and to $x$,
\begin{align*}
\pair{T'b_{n,s}}x&=\pair{b_{n,s}}{Tx}=(Tx)^n_s(\infty)=\lim_k(Tx)^n_s(i_k)=\lim_k\pair{g_{i_k}^{n,s}}{Tx}\\
&=\lim_k\pair{T'g^{n,s}_{i_k}}{x}=\pair ax+\lambda x^n_s(\infty)=\pair{a+\lambda b_{n,s}}x ,
\end{align*}
and Proposition~\ref{dualE}(a) yields $T'b_{n,s}=a+\lambda b_{n,s}$.
\end{proof}

For the rest of this section fix $T\in\LL(E)$ and choose $m\in\N$ with $T'(Z^{(1)})\subset Y_m$.

\begin{lemma}\label{levels}
$T'(Z^{(n)})\subset Y_{\max(m,n)}$ for every $n\in\N$.
\end{lemma}

\begin{proof}
This is true for $n=1$. Suppose it holds for some $n$ and let $k=\max(m,n)$. By Lemma~\ref{limit}, $T'b_{n,s}\in Y_k+\K b_{n,s}\subset Y_{\max(m,n+1)}$ for all $s$. By \eqref{cont} the operator $T'$ is continuous from $Z^{(n+1)}$ into some $Y_l$ with $l\ge\max(m,n+1)$, and $Y_{\max(m,n+1)}$ is closed in $Y_l$. By Proposition~\ref{dualE}(c), $T'(Z^{(n+1)})\subset Y_{\max(m,n+1)}$.
\end{proof}

For $n\ge m$ and $s\in\N$, Lemmas~\ref{levels} and \ref{limit} give
\begin{equation}\label{top}
T'b_{n,s}=a_{n,s}+\lambda_{n,s}b_{n,s},\qquad a_{n,s}\in Y_n .
\end{equation}
Since $0\neq b_{n,s}\in Z^{(n+1)}$ and $Y_n\cap Z^{(n+1)}=\{0\}$, the scalar $\lambda_{n,s}$ and the vector $a_{n,s}$ are uniquely determined by \eqref{top}.

\begin{lemma}\label{scalar}
There is $\lambda\in\K$ such that $\lambda_{n,s}=\lambda$ for all $n\ge m+1$ and all $s\in\N$.
\end{lemma}

\begin{proof}
Let $n\ge m$. By Lemma~\ref{levels}, $T'(Z^{(n+1)})\subset Y_{n+1}$. Let $D\colon Z^{(n+1)}\to Z^{(n+1)}$ be the composition of $T'|_{Z^{(n+1)}}$ with the projection of $Y_{n+1}$ onto $Z^{(n+1)}$ along $Y_n$. By \eqref{top},
\begin{equation}\label{eigen}
Db_{n,s}=\lambda_{n,s}b_{n,s}\qquad(s\in\N).
\end{equation}
In particular $\abs{\lambda_{n,s}}\le\norm{D}$. Fix $r\in\N$. By Lemma~\ref{limit}, applied to $(n+1,r)$ and to $(n+1,r+1)$, and by the uniqueness of the decomposition \eqref{top} on level $n+1$, there are $i_1<i_2<\cdots$ and $\mu\in\K$ such that $\lambda_{n,\code r{i_k}}\to\mu$ and, pointwise on $H_{n+1}$,
\[
Dg^{n+1,r}_{i_k}\to z+\lambda_{n+1,r}v^{n+1,r},\qquad Dg^{n+1,r+1}_{i_k}\to z'+\lambda_{n+1,r+1}v^{n+1,r+1},
\]
where $z,z'\in Z^{(n+1)}$ are the components of $a_{n+1,r}$, $a_{n+1,r+1}$ in $Z^{(n+1)}$. Dividing \eqref{eigen} for $s=\code r{i_k}$ by $\eps_r$ and letting $k\to\infty$, we obtain, as functionals on $H_{n+1}$,
\[
z+\tfrac12z'+\lambda_{n+1,r}v^{n+1,r}+\tfrac12\lambda_{n+1,r+1}v^{n+1,r+1}=\mu\bigl(v^{n+1,r}+\tfrac12v^{n+1,r+1}\bigr).
\]
Evaluate this at the element of $H_{n+1}$ whose entry number $r$ is $u_N$ and whose other entries are $0$, and let $N\to\infty$. By Lemma~\ref{dual}(b) we get $\lambda_{n+1,r}=\mu$. In the same way, with $r+1$ instead of $r$, $\lambda_{n+1,r+1}=\mu$. So
\[
\lambda_{n+1,r}=\lambda_{n+1,r+1}=\lim_k\lambda_{n,\code r{i_k}}\qquad(n\ge m,\ r\in\N).
\]
The first equality shows that for every $n\ge m+1$ the scalar $\lambda_{n,s}=:\lambda_n$ does not depend on $s$. For $n\ge m+1$ the second one then gives $\lambda_{n+1}=\lambda_n$.
\end{proof}

\begin{proof}[Proof of Theorem \ref{main}]
By Section~\ref{sec:space}, $E$ is a separable non-normable Fr\'echet space with a continuous norm. Let $T$, $m$, $\lambda$ be as above and put $S=T-\lambda I$. We claim that
\begin{equation}\label{range}
S'(F)\subset Y_{m+1}.
\end{equation}
For $n\le m+1$ we have $S'(Z^{(n)})\subset Y_{\max(m,n)}+Z^{(n)}\subset Y_{m+1}$ by Lemma~\ref{levels}. Suppose that $n\ge m+1$ and $S'(Z^{(n)})\subset Y_{m+1}$. Let $s\in\N$. By \eqref{top} and Lemma~\ref{scalar}, $S'b_{n,s}=a_{n,s}\in Y_n$. On the other hand, Lemma~\ref{limit} for $S$ and $Y_{m+1}$ gives $S'b_{n,s}=a+\varkappa b_{n,s}$ with $a\in Y_{m+1}\subset Y_n$ and $\varkappa\in\K$. Comparing the components in $Z^{(n+1)}$ we get $\varkappa=0$, so $S'b_{n,s}=a\in Y_{m+1}$. By Proposition~\ref{dualE}(c) and the continuity of $S'$ on $Z^{(n+1)}$ we conclude $S'(Z^{(n+1)})\subset Y_{m+1}$. This proves \eqref{range} by induction.

By \eqref{cont} for $S$ and \eqref{range}, $S'\colon Z^{(n)}\to Y_{m+1}$ is bounded for each $n$; let $\varkappa_n$ be its norm. For $x\in E$, Lemma~\ref{dual}(c) gives
\[
\norm{(Sx)^n}=\sup_s\norm{(Sx)^n_s}=\sup\bigl\{\abs{\pair{z}{Sx}}:s\in\N,\ z\in Z_{n,s},\ \norm{z}\le1\bigr\}\le\varkappa_n\,p_{m+1}(x),
\]
because $\abs{\pair z{Sx}}=\abs{\pair{S'z}x}\le\norm{S'z}\,p_{m+1}(x)$. Hence
\begin{equation}\label{bdd}
p_N(Sx)\le\max_{n\le N}\varkappa_n\;p_{m+1}(x)\qquad(x\in E,\ N\in\N),
\end{equation}
that is, $S$ maps the $0$-neighbourhood $\{x:p_{m+1}(x)\le1\}$ into a bounded set.
\end{proof}

\begin{remark}\label{preq}
By Proposition~\ref{dualE}(b), for each $n$ all dual norms of the normed spaces $(E,p_M)$, $M\ge n+2$, are equivalent on $(E,p_n)'$; they are equivalent to the norm of $Y_{n+2}$. This is the negation of condition $(*)$ of Bellenot and Dubinsky, so $E$ has no nuclear K\"othe quotient \cite[Theorem~2]{BD}. Moreover, $E$ is quasinormable by Proposition~\ref{necessary}(b) below, hence distinguished, so the strong topology of $E'=\bigcup_n(E,p_n)'$ is the inductive one. Since $Y_n\subset(E,p_n)'\subset Y_{n+2}$ with continuous inclusions, the strong dual of $E$ is the locally convex direct sum of the Banach spaces $Z^{(n)}$, and $E''\cong\prod_n(Z^{(n)})'$. In particular, $E''$ is a \emph{quojection} (a projective limit of a sequence of Banach spaces with surjective linking maps), which means that $E$ is a \emph{prequojection}; see \cite{MM}. The space $E$ itself is not a quojection, because a quojection with a continuous norm is normable. The condition on the weights in Lemma~\ref{incomp} is essential to the argument across different levels. If the weights $w_{n,s}$ did not depend on $n$, then $(x^n)_n\mapsto(x^{n+1})_n$ would be an operator on $E$ which is not of the form $\lambda I+S$ with $S$ bounded.
\end{remark}

\section{Consequences: Problems \ref{P3} and \ref{P4}}\label{sec:cor}

The following lemma collects known facts: the statement on hypercyclicity is \cite[Proposition~2]{Bo}, and the $m$-topologizability is due to \.Zelazko \cite[Proposition~12]{Ze}; see also \cite[Proposition~7]{Bo07}. We include the short proof.

\begin{lemma}\label{seminorm}
Let $G\neq\{0\}$ be a Fr\'echet space with fundamental system of seminorms $p_1\le p_2\le\cdots$, let $S\in\LB(G)$ and $T=\lambda I+S$. There is $k\in\N$ with $p_k\ne0$ and for every $N\ge k$ there is $C_N\ge1$ such that
\[
p_N(T^jx)\le C_N^{\,j}\,p_N(x)\qquad(x\in G,\ j\in\N).
\]
In particular $T$ is $m$-topologizable, and $\mu T$ is not hypercyclic if $\abs{\mu}\,C_k\le1$.
\end{lemma}

\begin{proof}
Choose $k$ such that $p_k\neq0$ and $S$ maps $\{x:p_k(x)\le1\}$ into a bounded set. For $N\ge k$ there is $c_N$ with $p_N(Sx)\le c_Np_k(x)\le c_Np_N(x)$, hence $p_N(Tx)\le(\abs\lambda+c_N)p_N(x)$ and the estimate follows by iteration with $C_N=1+\abs\lambda+c_N$. It shows that $T$ is $m$-topologizable, because it suffices to consider the seminorms $p_N$ with $N\ge k$. If $\abs\mu C_k\le1$, then $p_k((\mu T)^jx)\le p_k(x)$ for all $j$. So the orbit of $x$ under $\mu T$ does not meet the non-empty open set $\{y:p_k(y)>p_k(x)\}$.
\end{proof}

\begin{proof}[Proof of Corollary \ref{cor}]
By Theorem~\ref{main} and Lemma~\ref{seminorm}, (b) holds, and (a) holds with $\mu_0=1/C_k$. Since $E$ is separable and non-normable, it is a counterexample to Problem~\ref{P3}; since it also has a continuous norm, it is a counterexample to Problem~\ref{P4}. Part (c) is \cite[Proposition~1(i)]{Bo}: write $P=\lambda I+S$ with $S$ bounded. If $\lambda=1$, then the identity of $(I-P)(E)$ is the restriction of $-S$; if $\lambda\ne1$, then the identity of $P(E)$ is the restriction of $(1-\lambda)^{-1}S$. A Fr\'echet space with bounded identity is a Banach space.
\end{proof}

\begin{remark}
In \cite{Bo}, after Remark~1, it is said to be unclear whether every non-normable Fr\'echet space $G$ admits an operator $T$ such that $T(U)$ is not absorbed by $U$ for every absolutely convex open $0$-neighbourhood $U\neq G$. The space $E$ shows that this is not the case: by Lemma~\ref{seminorm}, for every $T\in\LL(E)$ the sets $U=\{x:p_N(x)<1\}$ with $N$ large satisfy $T(U)\subset C_NU$. By Theorem~\ref{nuclear} below, applied with $U=\{x:p(x)<1\}$, it fails even for some nuclear spaces.
\end{remark}

\section{Nuclear power series spaces: Problem \ref{P3}, and Problem \ref{P2} for real scalars}\label{sec:nuclear}

The space $E$ of Theorem~\ref{main} is not Montel. We now show that the answer to Problem~\ref{P3} is negative also for Fr\'echet--Montel spaces, even for nuclear Fr\'echet spaces with a basis, and that for \emph{real} scalars the same is true for Problem~\ref{P2}. The example is a power series space of infinite type with a rapidly increasing exponent sequence. For $\alpha=(\alpha_j)_{j\in\N}$ with $0<\alpha_1\le\alpha_2\le\cdots\to\infty$ let
\[
\Lambda_\infty(\alpha)=\Bigl\{x=(x_j)_j:\ p_k(x)=\sum_j\abs{x_j}e^{k\alpha_j}<\infty\ \text{ for all }k\in\N\Bigr\}.
\]
Suppose that $\alpha_{j+1}/\alpha_j\to\infty$. Then $\alpha_{j+1}\ge2\alpha_j$ for large $j$, so $j/\alpha_j\to0$ and $\sum_je^{-\alpha_j}<\infty$. Hence $\Lambda_\infty(\alpha)$ is a nuclear Fr\'echet space by the Grothendieck--Pietsch criterion. In particular it is an infinite-dimensional Fr\'echet--Montel space, so it is separable and not normable.

\begin{theorem}\label{nuclear}
Let $\alpha_{j+1}/\alpha_j\to\infty$ and $T\in\LL(\Lambda_\infty(\alpha))$. There are a continuous seminorm $p\ne0$ on $\Lambda_\infty(\alpha)$ and $C>0$ such that $p(Tx)\le Cp(x)$ for all $x$. Consequently, $\mu T$ is not hypercyclic if $\abs\mu\le1/C$.
\end{theorem}

This contains Theorem~\ref{nuclearintro}, with $\mu_0=1/C$. The condition on $\alpha$ cannot be omitted: the differentiation operator on $H(\C)\cong\Lambda_\infty(j)$, where $e_j$ corresponds to $z^{j-1}$, and all its non-zero multiples are hypercyclic \cite{GEP}; for real scalars take the same matrix on the real space $\Lambda_\infty(j)$.

The idea of the proof is the following. Dubinsky and Vogt \cite[Lemma~2.1]{DV} gave examples of nuclear power series spaces on which every operator is the sum of a diagonal operator and a compact one. For rapidly increasing $\alpha$, the off-diagonal entries of the matrix of $T$ decay rapidly after a suitable diagonal change of coordinates. We show that the part of $T$ which belongs to the diagonal entries of modulus less than $\rho$ can be split off for suitable radii $\rho$, because the small denominators which occur are then harmless.

\begin{proof}
Let $Te_j=\sum_it_{ij}e_i$. For every $N\in\N$ there are $K(N)\in\N$ and $C_N$ with
\begin{equation}\label{contT}
\sum_i\abs{t_{ij}}e^{N\alpha_i}\le C_Ne^{K(N)\alpha_j}\qquad(j\in\N).
\end{equation}
Put $k=K(1)+2$ and $a_{ij}=t_{ij}e^{k(\alpha_i-\alpha_j)}$. We identify $x\in\Lambda_\infty(\alpha)$ with $y=(x_je^{k\alpha_j})_j\in\ell_1$. Then $\norm{y}_1=p_k(x)$, and $Tx$ is identified with $Ay$, where $A=(a_{ij})$; by \eqref{contT} for $N=k$ we have $\sum_{i,j}\abs{a_{ij}}\abs{y_j}<\infty$ for these $y$. (The matrix $A$ need not define a bounded operator on $\ell_1$.)

\emph{Step 1: the off-diagonal entries of $A$.} If $i<j$, then \eqref{contT} with $N=1$ gives
\[
\abs{a_{ij}}\le C_1e^{K(1)\alpha_j+k\alpha_i-k\alpha_j}\le C_1e^{-2\alpha_j+k\alpha_{j-1}} .
\]
If $i>j$, then \eqref{contT} with $N=k+1$ gives
\[
\abs{a_{ij}}\le C_{k+1}e^{K(k+1)\alpha_j-\alpha_i}\le C_{k+1}e^{K(k+1)\alpha_{i-1}-\alpha_i} .
\]
Since $\alpha_{n-1}/\alpha_n\to0$ and $n/\alpha_n\to0$, there is $n_0\ge2$ such that
\begin{equation}\label{offdiag}
\abs{a_{ij}}\le2^{-10\max(i,j)}\qquad\text{if }i\ne j\text{ and }\max(i,j)>n_0 .
\end{equation}

\emph{Step 2: choice of a radius.} Let $d_j=a_{jj}$ and $F=\{1,\dots,n_0\}$. For $I,J\subset\N$ we write $A_{IJ}=(a_{ij})_{i\in I,j\in J}$. Let $M$ be the norm of $A_{FF}$ on $\ell_1(F)$. The set of all $\rho\in[2M+1,2M+2]$ such that $\babs{\abs{d_j}-\rho}<2^{-j-2}$ for some $j>n_0$ has measure at most $\sum_{j>n_0}2^{-j-1}<1$. So we can fix $\rho\in[2M+1,2M+2]$ with $\babs{\abs{d_j}-\rho}\ge2^{-j-2}$ for all $j>n_0$. Let
\[
S=F\cup\{j>n_0:\abs{d_j}<\rho\},\qquad Q=\{j>n_0:\abs{d_j}>\rho\}.
\]
For $i\in S\setminus F$ and $j\in Q$ we have
\begin{equation}\label{denom}
\abs{d_j-d_i}\ge(\abs{d_j}-\rho)+(\rho-\abs{d_i})\ge2^{-\min(i,j)-2} ,
\end{equation}
and for $j\in Q$ the operator $d_j-A_{FF}$ is invertible on $\ell_1(F)$ with $\norm{(d_j-A_{FF})^{-1}}\le(\abs{d_j}-M)^{-1}\le1$.

\emph{Step 3: a Riccati equation.} If $Q=\emptyset$, then $S=\N$, and Step~4 holds with $\pi(y)=y$ and $\widetilde A=A$, without the terms which contain $R$. So let $Q\neq\emptyset$. For a matrix $R=(r_{ij})_{i\in S,j\in Q}$ let
\[
\triple{R}=\sup_{i\in S,\,j\in Q}2^{5\max(i,j)}\abs{r_{ij}} .
\]
We claim that there is $R$ with $\triple{R}\le1$ and
\begin{equation}\label{riccati}
A_{SQ}+RA_{QQ}=(A_{SS}+RA_{QS})R .
\end{equation}
Let $A_{SS}=A_0+A_1$, where $A_0$ is the direct sum of $A_{FF}$ and the diagonal matrix with entries $d_i$, $i\in S\setminus F$, and let $A_{QQ}=\operatorname{diag}(d_j)_{j\in Q}+G$. All non-zero entries of $A_{SQ}$, $G$, $A_1$ and $A_{QS}$ are of the form $a_{lm}$ with $l\neq m$ and $\max(l,m)>n_0$, so by \eqref{offdiag}
\[
\abs{a_{lm}}\le2^{-10\max(l,m)}\le2^{-5l-5m}
\]
for these entries. Consequently, if $\triple{R}\le1$, then all products in \eqref{riccati} converge absolutely, and with
\[
\Omega(R)=-A_{SQ}-RG+A_1R+RA_{QS}R
\]
equation \eqref{riccati} is equivalent to
\begin{equation}\label{fix}
(d_j-d_i)\,r_{ij}=\Omega(R)_{ij}\ \ (i\in S\setminus F),\qquad(d_j-A_{FF})(r_{ij})_{i\in F}=(\Omega(R)_{ij})_{i\in F}\qquad(j\in Q).
\end{equation}
Let $\triple{R}\le1$. Then $\abs{r_{ij}}\le2^{-5i}$ and $\abs{r_{ij}}\le2^{-5j}$. For $i\in S$ and $j\in Q$ we obtain
\begin{align*}
\abs{(A_{SQ})_{ij}}&\le2^{-10\max(i,j)}, &
\abs{(RG)_{ij}}&\le\sum_{m>n_0}2^{-5i}\,2^{-5m-5j}\le2^{-5i-5j-5n_0},\\
\abs{(A_1R)_{ij}}&\le\sum_{m}2^{-5i-5m}\,2^{-5j}, &
\abs{(RA_{QS}R)_{ij}}&\le\sum_{m>n_0}\sum_{l}2^{-5i}\,2^{-5m-5l}\,2^{-5j}\le2^{-5i-5j-5n_0}.
\end{align*}
In the third sum only those $m\in S$ occur for which $\max(i,m)>n_0$. So it is at most $2^{-5i-5j-5n_0}$ if $i\in F$, and at most $2^{-5i-5j}$ if $i\in S\setminus F$; in the latter case $\min(i,j)>n_0$. In the first estimate, $\max(i,j)\ge j>n_0$ and therefore $5\max(i,j)\ge3n_0+2\min(i,j)$. Hence each of the four terms is at most $2^{-3n_0}\,2^{-5\max(i,j)-2\min(i,j)}$, and
\[
\abs{\Omega(R)_{ij}}\le2^{2-3n_0}\,2^{-5\max(i,j)-2\min(i,j)} .
\]
Let $\Phi(R)$ be the matrix $(\hat r_{ij})$ which solves \eqref{fix} with $\hat r_{ij}$ instead of $r_{ij}$ on the left-hand sides. By \eqref{denom}, $\abs{\hat r_{ij}}\le2^{4-3n_0}2^{-5\max(i,j)}$ if $i\in S\setminus F$. If $i\in F$, then $i<j$ and
\[
\abs{\hat r_{ij}}\le\sum_{l\in F}\abs{\Omega(R)_{lj}}\le2^{2-3n_0}2^{-5j}\sum_{l\in F}2^{-2l}\le2^{2-3n_0}2^{-5j} .
\]
As $n_0\ge2$, we get $\triple{\Phi(R)}\le\frac14$. In the same way, if also $\triple{R'}\le1$, then
\[
\Omega(R)-\Omega(R')=-(R-R')G+A_1(R-R')+(R-R')A_{QS}R+R'A_{QS}(R-R')
\]
yields $\triple{\Phi(R)-\Phi(R')}\le\frac14\triple{R-R'}$. The set of all $R$ with $\triple{R}\le1$ is a closed ball in a weighted $\ell_\infty$-space, hence a complete metric space. By Banach's fixed point theorem there is $R$ with $\triple{R}\le1$ and $\Phi(R)=R$, that is, \eqref{riccati} holds.

\emph{Step 4: conclusion.} For $y\in\ell_1$ let $y_S=(y_j)_{j\in S}$, $y_Q=(y_j)_{j\in Q}$ and $\pi(y)=y_S+Ry_Q\in\ell_1(S)$. Since $\sum_i2^{-5\max(i,j)}\le1$ for all $j$, we have $\norm{\pi(y)}_1\le\norm{y}_1$. The matrix $\widetilde A=A_{SS}+RA_{QS}$ defines a bounded operator on $\ell_1(S)$: the norm of $A_0$ is at most $\max(M,\rho)=\rho$, and by \eqref{offdiag} and the estimates for $R$ the operators $A_1$ and $RA_{QS}$ have norms at most $\frac12$. Let $y$ correspond to $x\in\Lambda_\infty(\alpha)$. Since $\sum_{i,j}\abs{a_{ij}}\abs{y_j}<\infty$ and $\sum_i\abs{r_{ij}}\le1$ for all $j$, all series below converge absolutely, and \eqref{riccati} gives
\[
\pi(Ay)=A_{SS}y_S+A_{SQ}y_Q+R(A_{QS}y_S+A_{QQ}y_Q)=(A_{SS}+RA_{QS})(y_S+Ry_Q)=\widetilde A\,\pi(y).
\]
So $p(x)=\norm{\pi(y)}_1$ defines a seminorm on $\Lambda_\infty(\alpha)$ with $p\le p_k$, $p(e_1)=e^{k\alpha_1}\neq0$, because $1\in S$, and $p(Tx)\le(\rho+1)\,p(x)$ for all $x$.

If $\abs\mu(\rho+1)\le1$, then $p((\mu T)^nx)\le p(x)$ for all $n$, so the orbit of $x$ under $\mu T$ does not meet the non-empty open set $\{z:p(z)>p(x)\}$.
\end{proof}

\subsection*{Chaotic operators on real spaces}

In \cite{Bo} all spaces are complex, and the complex space $\Lambda_\infty(\alpha)$ admits a chaotic operator by \cite[Theorem~3]{Bo} (due to de la Rosa, Frerick, Grivaux and Peris~\cite{dRFGP}). For real scalars the situation is different. In the case of Banach spaces this was observed by de la Rosa, Frerick, Grivaux and Peris \cite[Section~4]{dRFGP}: a real Banach space with an unconditional basis due to Gowers, on which every operator is the sum of a diagonal operator and a strictly singular one, admits no chaotic operator. The next result, which is Theorem~\ref{realintro}, is an analogue for nuclear spaces. Its proof uses the estimate \eqref{contT}, but not Theorem~\ref{nuclear}.

\begin{theorem}\label{real}
Let $\alpha_{j+1}/\alpha_j\to\infty$. The real nuclear Fr\'echet space $\Lambda_\infty(\alpha)$ does not admit a chaotic operator.
\end{theorem}

\begin{proof}
Let $\Lambda$ be the real space $\Lambda_\infty(\alpha)$, and let $\Lambda_{\C}=\Lambda+i\Lambda$ be the complex one. For $T\in\LL(\Lambda)$ let $T_{\C}\in\LL(\Lambda_{\C})$ be the complex linear extension of $T$, and let $(t_{ij})$ be the matrix of $T$, so that \eqref{contT} holds.

\emph{Step 1: $T=D+V$ with a diagonal operator $D$ and a compact operator $V$.} Let $Dx=(t_{jj}x_j)_j$ and $V=T-D$. By \eqref{contT}, $D$ is continuous. For $N\in\N$ and $j\ge2$ we have
\begin{align*}
\sum_{i<j}\abs{t_{ij}}e^{N\alpha_i}&\le e^{N\alpha_{j-1}}\sum_i\abs{t_{ij}}e^{\alpha_i}\le C_1e^{N\alpha_{j-1}+K(1)\alpha_j},\\
\sum_{i>j}\abs{t_{ij}}e^{N\alpha_i}&\le e^{-\alpha_{j+1}}\sum_i\abs{t_{ij}}e^{(N+1)\alpha_i}\le C_{N+1}e^{K(N+1)\alpha_j-\alpha_{j+1}} .
\end{align*}
Since $\alpha_{j+1}/\alpha_j\to\infty$, for large $j$ the first sum is at most $C_1e^{(K(1)+1)\alpha_j}$ and the second one is at most $C_{N+1}$; for the finitely many other $j$ both sums are finite. Hence with $M=K(1)+1$ there are constants $C_N'$ such that
\begin{equation}\label{Vcompact}
p_N(V_{\C}x)\le C_N'\,p_M(x)\qquad(x\in\Lambda_{\C},\ N\in\N).
\end{equation}
So $V_{\C}$ maps a $0$-neighbourhood into a bounded set, and bounded sets are relatively compact.

\emph{Step 2: if $z\in\C\setminus\mathbb{R}$ is an eigenvalue of $T_{\C}$, then there is $f\in(\Lambda_{\C})'\setminus\{0\}$ with $f\circ T_{\C}=zf$.} Let $z=a+ib$ with $a,b\in\mathbb{R}$, $b\ne0$. The numbers $t_{jj}$ are real, so $\abs{t_{jj}-z}\ge\abs b$ for all $j$. Therefore $D_{\C}-z$ is an isomorphism of $\Lambda_{\C}$, and
\[
T_{\C}-z=(D_{\C}-z)(I+W)\qquad\text{with}\quad W=(D_{\C}-z)^{-1}V_{\C}.
\]
Let $X$ be the completion of $(\Lambda_{\C},p_M)$. By \eqref{Vcompact}, $W$ extends to a continuous operator $\widehat W\colon X\to\Lambda_{\C}$. It maps the unit ball of $X$ into a relatively compact subset of $\Lambda_{\C}$, so it is compact as an operator on the Banach space $X$. Since $z$ is an eigenvalue of $T_{\C}$, the operator $I+\widehat W$ is not injective on $X$. By the Riesz theory there is $g\in X'\setminus\{0\}$ with $g\circ(I+\widehat W)=0$. As $\Lambda_{\C}$ is dense in $X$, the restriction of $g$ to $\Lambda_{\C}$ is not zero, and $f=g\circ(D_{\C}-z)^{-1}$ has the required properties: $f\circ(T_{\C}-z)=g\circ(I+W)=0$.

\emph{Step 3: if $T$ is hypercyclic, then $T_{\C}$ has no eigenvalue in $\C\setminus\mathbb{R}$.} Otherwise take $z=a+ib$ and $f$ as in Step~2. Let $f_1$ and $f_2$ be the real and the imaginary part of the restriction of $f$ to $\Lambda$, and let $\Phi=(f_1,f_2)\colon\Lambda\to\mathbb{R}^2$. Then $\Phi\neq0$ and $\Phi T=B\Phi$ with $B=\bigl(\begin{smallmatrix}a&-b\\b&a\end{smallmatrix}\bigr)$. So $\Phi$ maps dense orbits of $T$ to dense orbits of $B$ in the non-zero finite-dimensional space $\Phi(\Lambda)$. This is impossible, because no operator on such a space is hypercyclic \cite{GEP}.

\emph{Step 4: conclusion.} Suppose that $T$ is hypercyclic, and let $x\in\Lambda$ be a periodic point, $T^qx=x$. Then $x=\sum_{\mu^q=1}x_\mu$ with $x_\mu=\frac1q\sum_{l=0}^{q-1}\mu^{-l}T_{\C}^{\,l}x$, and $T_{\C}x_\mu=\mu x_\mu$. By Step~3, $x_\mu=0$ if $\mu\ne\pm1$. Hence $T^2x=x$. If the periodic points of $T$ were dense, it would follow that $T^2=I$, in contradiction to the hypercyclicity of $T$.
\end{proof}

The condition on $\alpha$ is essential here, too: the real space $\Lambda_\infty(\alpha)\oplus\Lambda_\infty(\alpha)$ is isomorphic to the power series space with exponents $\alpha_1,\alpha_1,\alpha_2,\alpha_2,\dots$, and it does admit a chaotic operator, because it is the complex space $\Lambda_\infty(\alpha)$ regarded as a real space.

\section{Further remarks on Problems \ref{P1} and \ref{P2}}\label{sec:remarks}

\subsection{Necessary conditions}

The next result complements \cite[Proposition~1]{Bo}. It shows that a solution to Problem~\ref{P1} cannot have a basis, and it limits the use of Problem~\ref{P1} for the solution of Problem~\ref{P2}.

\begin{proposition}\label{necessary}
Let $G$ be a non-normable Fr\'echet space such that $\LL(G)=\K I+\LB(G)$.
\begin{enumerate}
\item The identity of $G$ is not the pointwise limit of an equicontinuous net of bounded operators. In particular, $G$ does not have the bounded approximation property.
\item $G$ is quasinormable. If $G$ is Montel, then it is a Schwartz space.
\end{enumerate}
\end{proposition}

\begin{proof}
Let $p_1\le p_2\le\cdots$ be a fundamental system of seminorms and $U_n=\{x:p_n(x)\le1\}$. For $T\in\LL(G)$ let $\norm{T}_{k,n}=\sup\{p_n(Tx):x\in U_k\}\in[0,\infty]$. For $\mathbf K=(K(N))_N\in\N^\N$ let $L_{\mathbf K}$ be the space of all $T\in\LL(G)$ with $\norm{T}_{K(N),N}<\infty$ for all $N$, and let $B_k$ be the space of all $T\in\LL(G)$ with $\norm{T}_{k,n}<\infty$ for all $n$. With the indicated seminorms these are Fr\'echet spaces, continuously included in $\LL(G)$ with the topology of pointwise convergence. We have $\LB(G)=\bigcup_kB_k$, and since $I\notin\LB(G)$ the maps $\K\times B_k\to\LL(G)$, $(\lambda,S)\mapsto\lambda I+S$, are injective. As $L_{\mathbf K}\subset\bigcup_k(\K I+B_k)$, Grothendieck's factorization theorem \cite[24.33]{MV} yields $k$ such that $L_{\mathbf K}\subset\K I+B_k$, and the map $T=\lambda I+S\mapsto(\lambda,S)$ is continuous from $L_{\mathbf K}$ to $\K\times B_k$. For $S\in L_{\mathbf K}\cap\LB(G)$ the scalar is $0$. So for every $\mathbf K$ there is $k$ such that for every $n$ there are $N_0$ and $C$ with
\begin{equation}\label{factor}
\norm{S}_{k,n}\le C\max_{N\le N_0}\norm{S}_{K(N),N}\qquad(S\in L_{\mathbf K}\cap\LB(G)),
\end{equation}
and \eqref{factor} remains true if $k$ is replaced by a larger number.

(a) Let $(S_\alpha)$ be an equicontinuous net in $\LB(G)$ which converges pointwise to $I$. Equicontinuity means that there is $\mathbf K$ with $\sup_\alpha\norm{S_\alpha}_{K(N),N}<\infty$ for all $N$. By \eqref{factor} there are $k$ and constants $C_n$ with $p_n(x)=\lim_\alpha p_n(S_\alpha x)\le C_np_k(x)$ for all $x$ and $n$. So $G$ is normable, a contradiction.

(b) Suppose that $G$ is not quasinormable. By \cite[Lemma~26.14]{MV} there is $p\in\N$ such that for every $q$ there are $k(q)\in\N$ and $\eps(q)\in(0,1)$ with $U_q\not\subset LU_{k(q)}+\eps(q)U_p$ for all $L>0$. By the Hahn--Banach theorem, for every $q$ and $L$ there is $u\in G'$ with
\begin{equation}\label{flat}
\norm{u}'_q\ge1,\qquad\norm{u}'_{k(q)}\le1/L,\qquad\norm{u}'_p\le1/\eps(q),
\end{equation}
where $\norm{u}'_n=\sup\{\abs{u(x)}:x\in U_n\}$. Let $K(N)=\max\{p,k(1),\dots,k(N-1)\}$, take $k$ from \eqref{factor}, and let $q=\max(k,p)$. Since $G$ is not normable, there are $n>q$ and $y_j\in G$ with $p_q(y_j)\le1$ and $p_n(y_j)\ge j$. Choose $u_j$ satisfying \eqref{flat} with $L=1+p_j(y_j)$ and let $S_j(x)=u_j(x)y_j$. Then $\norm{S_j}_{q,n}=\norm{u_j}_q'\,p_n(y_j)\ge j$. If $N\le q$, then $\norm{S_j}_{K(N),N}\le\norm{u_j}'_p\,p_q(y_j)\le1/\eps(q)$. If $N>q$, then $K(N)\ge k(q)$ and $\norm{S_j}_{K(N),N}\le p_N(y_j)/(1+p_j(y_j))\le1$ for $j\ge N$. This contradicts \eqref{factor} (with $q$ instead of $k$). The second statement holds because quasinormable Fr\'echet--Montel spaces are Schwartz spaces.
\end{proof}

If a Fr\'echet--Montel space $G$ solved Problem~\ref{P1}, then it would admit no chaotic operator, as Bonet observed \cite[Section~3]{Bo}. By Proposition~\ref{necessary}, such a $G$ would have to be a Fr\'echet--Schwartz space without the bounded approximation property. The space $E$ of Theorem~\ref{main} is not Montel, since by Lemma~\ref{extend} it contains closed subspaces isomorphic to the infinite-dimensional Banach spaces $J^0_{n,s}$. We do not know whether a Fr\'echet--Montel solution of Problem~\ref{P1} exists.


\begin{thebibliography}{99}
\small
\setlength{\itemsep}{1pt plus 1pt}
\setlength{\parsep}{1pt}
\bibitem{BD} S.\,F. Bellenot, E. Dubinsky, \emph{Fr\'echet spaces with nuclear K\"othe quotients}, Trans. Amer. Math. Soc. 273 (1982), 579--594.
\bibitem{Bo07} J. Bonet, \emph{Topologizable operators on locally convex spaces}, in: Topological Algebras and Applications, Contemp. Math. 427, Amer. Math. Soc., Providence, RI, 2007, 103--108.
\bibitem{Bo} J. Bonet, \emph{A problem on the structure of Fr\'echet spaces}, Rev. R. Acad. Cienc. Exactas F\'is. Nat. Ser. A Mat. RACSAM 104 (2010), 427--434.
\bibitem{dRFGP} M. de la Rosa, L. Frerick, S. Grivaux, A. Peris, \emph{Frequent hypercyclicity, chaos, and unconditional Schauder decompositions}, Israel J. Math. 190 (2012), 389--399. The results on Fr\'echet spaces are contained in the first version, arXiv:1005.1416v1 (May 2010), but not in the second one.
\bibitem{DV} E. Dubinsky, D. Vogt, \emph{Complemented subspaces in tame power series spaces}, Studia Math. 93 (1989), 71--85.
\bibitem{GEP} K.-G. Grosse-Erdmann, A. Peris Manguillot, \emph{Linear Chaos}, Springer, London, 2011.
\bibitem{MV} R. Meise, D. Vogt, \emph{Introduction to Functional Analysis}, Clarendon Press, Oxford, 1997.
\bibitem{MM} G. Metafune, V.\,B. Moscatelli, \emph{Quojections and prequojections}, in: Advances in the Theory of Fr\'echet Spaces (T.~Terzio\u{g}lu, ed.), Kluwer, Dordrecht, 1989, 235--254.
\bibitem{Ze} W. \.Zelazko, \emph{Operator algebras on locally convex spaces}, in: Topological Algebras and Applications, Contemp. Math. 427, Amer. Math. Soc., Providence, RI, 2007, 431--442.
\end{thebibliography}
\end{document}